\documentclass[12pt]{amsart}
\usepackage{amsfonts,amsmath,amsthm,amscd,amssymb,latexsym,amsbsy,pb-diagram,caption,url}
\usepackage[space, noadjust]{cite}
\usepackage[mathscr]{eucal}
\usepackage[T2A]{fontenc}
\usepackage[cp1251]{inputenc}
\usepackage[english]{babel}
\usepackage{tikz}
\usepackage{bm}
\usetikzlibrary{positioning}
\usepackage{geometry}
\usepackage[hidelinks]{hyperref}

\usepackage{boxedminipage}
\usepackage{enumitem}

\usepackage{comment}

\newtheorem{thm}{Theorem}[section]

\newtheorem{lem}[thm]{Lemma}
\newtheorem{prop}[thm]{Proposition}

\newtheorem{con}[thm]{Conjecture}
\theoremstyle{definition}
\newtheorem{defn}[thm]{Definition}
\newtheorem{alg}[thm]{Algorithm}
\theoremstyle{remark}
\newtheorem{rem}[thm]{Remark}
\newtheorem{exa}[thm]{Example}
\numberwithin{equation}{section}
\newcommand{\Sp}[1]{\operatorname{Sp}(#1)}

\usepackage{tkz-euclide}
\begin{document}

\title[On the maximum number of balls in finite metric spaces]{On the maximum number of balls in finite metric spaces}

\author{Evgeniy Petrov}

\address{Institute of Applied Mathematics and Mechanics of NAS of Ukraine,  Dobrovolskogo str. 1, 84100 Slovyansk, Ukraine}

\email{eugeniy.petrov@gmail.com}

\author{Igor Potapov}

\address{School of Computer Science and Informatics, University of Liverpool, Ashton Building, Liverpool, L69 3DR, UK}

\email{potapov@liverpool.ac.uk}

\subjclass{Primary 54E35, 05D05; Secondary 54E25, 54E99}

\keywords{
finite metric space,
semimetric space,
ordinal space,
metric ball,
extremal combinatorics}

\begin{abstract}
Let $b_n$ be the maximum number of distinct balls in an
$n$-point metric space. We prove that, for $n\geqslant4$,
$b_n=n^2-n$ if $n$ is even and $b_n=n^2-n-1$ if $n$ is odd.
This settles the extremal problem in Conjecture~6.1 of~\cite{PK20}.
The same extremal values hold for finite semimetric and ordinal spaces.
We also give an asymptotically optimal algorithm for constructing
extremal metric spaces of even cardinality.
\end{abstract}

\maketitle

\section{Introduction} 
Soltan and Cheban~\cite{SC82} considered the number of distinct balls
in a finite metric space in 1982. If $K(X)$ denotes the number of
distinct closed balls in an $n$-point metric space $X$, their estimates
give
\[
n+1\leqslant K(X)\leqslant n(n-1),\qquad n\geqslant3.
\]
They also obtained bounds for particular classes of metric spaces.
Here balls are counted as subsets of $X$: different centres and radii
may determine the same ball. We are concerned with the sharpness
of the upper bound.

The family of balls of a finite metric space depends only on the
order of its distances. This observation is closely related to the
notion of an ordinal space introduced in~\cite{PK20}. In that paper,
a conjecture on the maximum number of balls was formulated for finite
ordinal spaces, see Conjecture~\ref{cofin1} below. The authors
noted that the same extremal problem can be posed for metric spaces.

Questions about families of balls also occur in graph theory.
Chepoi, Estellon, and Vax\`es~\cite{CEV07} showed that a planar graph
of diameter at most $2R$ can be covered by a bounded number of balls
of radius $R$, independently of the graph and of $R$.
Bousquet and Thomass\'e~\cite{BT15} obtained packing and hitting
results for balls of fixed radius using distance VC-dimension.

In finite ultrametric spaces, the inclusion relation on balls is
described by a rooted tree. Dovgoshey~\cite{D19} characterised
families of subsets that arise as the ball family of a finite
ultrametric space. Relations between weak similarities,
ball-preserving bijections, representing trees and Hasse diagrams
were studied in~\cite{P18}. One can also retain the centre and
radius of a ball, rather than identify balls that coincide as
sets. This leads to the notion of formal balls, used in the
computational models of Edalat and Heckmann~\cite{EH98},
the categorical approach of Rutten~\cite{R98}, and the study
of completeness of partial metric spaces by Romaguera and
Valero~\cite{RV09}.

Covering and packing by balls underlie the notions of
$\varepsilon$-entropy and $\varepsilon$-capacity of Kolmogorov
and Tikhomirov~\cite{KT61}. Random coverings were considered by
Hoffmann-J{\o}rgensen~\cite{MR341556}, and Behrends and
Kadets~\cite{MR1880727} characterised finite-dimensional Banach
spaces by the small ball property. For the effect of enlarging
balls in covering problems, see Dovgoshey and Martio~\cite{MR2429916}.
Singh and Narang~\cite{MR4333324} studied the relations between
open and closed balls, closures and interiors. Another aspect is
the intersection of balls: the work of Aronszajn and
Panitchpakdi~\cite{AP56} relates hyperconvexity to extensions of
nonexpansive mappings. Miesch and Pav\'on~\cite{MR4649057} showed
that every complete $4$-hyperconvex metric space is finitely
hyperconvex.

Write $b_n$ for the largest possible number of distinct balls in
an $n$-point metric space. We prove that
\[
b_n=
\begin{cases}
n^2-n, & n\geqslant4 \text{ even},\\
n^2-n-1, & n\geqslant5 \text{ odd},
\end{cases}
\]
while $b_1=1$, $b_2=3$ and $b_3=6$.
The difference between the even and odd cases comes from the
number of balls of cardinality $n-1$. The proof for even $n$
gives an explicit construction, from which the odd case is
obtained by adjoining one point. The same extremal values hold
for finite semimetric and ordinal spaces. 

Let $X$ be a nonempty set. A \emph{semimetric} on $X$ is a mapping
$d\colon X\times X\to[0,\infty)$ such that
\[
d(x,y)=0\ \Longleftrightarrow\ x=y,\qquad
d(x,y)=d(y,x)
\]
for all $x,y\in X$. If, in addition,
$d(x,y)\leqslant d(x,z)+d(z,y)$ for all $x,y,z\in X$, then $d$
is a \emph{metric}. The pairs $(X,d)$ are called semimetric and
metric spaces, respectively. Semimetric spaces were first
considered by Fr\'echet~\cite{Fr06} under the name ``classes (E)'';
see also~\cite{Ch17,Ni27,Wi31,Fr37,PS22}.

For $r>0$ and $x_0\in X$, the open and closed balls in a
semimetric space $(X,d)$ are
\[
B_r(x_0)=\{x\in X:d(x,x_0)<r\},\qquad
B_r[x_0]=\{x\in X:d(x,x_0)\leqslant r\},
\]
respectively. When $X$ is finite, the two families of balls
coincide.

We recall the definitions of ordinal spaces and their balls
from~\cite{PK20}.
\begin{defn}\label{d2.3}
An \emph{ordinal space} is a triple $(X,L,\delta)$, where $X$ is a
nonempty set, $L$ is a linearly ordered set with least element $0$,
and $\delta\colon X\times X\to L$ is surjective and satisfies
\[
\delta(x,y)=\delta(y,x),\qquad
\delta(x,y)=0\ \Longleftrightarrow\ x=y
\]
for all $x,y\in X$.
\end{defn}

\begin{rem}
Every semimetric space $(X,d)$ determines an ordinal space
$(X,L,d)$, where $L=d(X\times X)$ is equipped with the order
inherited from $[0,\infty)$.
\end{rem}

For a linearly ordered set $S$, a \emph{cut} $(A,B)$ is a
decomposition $S=A\cup B$ such that every element of $A$ is
less than every element of $B$. We call $A$ the initial segment
and $B$ the complementary final segment.
For a point $c$ of an ordinal space $(X,L,\delta)$, put
\[
\Sp{c}=\{\delta(c,x):x\in X\}.
\]
The set $\Sp{c}$ is called the spectrum at $c$.
\begin{defn}\label{d2.5}
Let $(X,L,\delta)$ be an ordinal space and let $(A,B)$ be a cut
of $\Sp{c}$, where $c\in X$ and $A\neq\varnothing$. The set
\[
B_c=B[c](A,B)=\{x\in X:\delta(c,x)\in A\}
\]
is called a \emph{ball} at $c$ corresponding to the cut $(A,B)$.
\end{defn}
The notions of open and closed balls are not used for ordinal
spaces; see Remark~3.2 in~\cite{PK20}.
The following conjecture was formulated in~\cite{PK20}.
\begin{con}\label{cofin1}
The maximum number of distinct balls among all ordinal
spaces of cardinality $n\geqslant 1$ is equal to $c_n$, where
\[
c_1=1,\quad c_2=3,\quad c_3=6,\quad c_4=12,\quad
c_5=19,\quad c_6=29,\quad c_7=40,\ldots
\]
are the successive terms of the sequence A263511
from~\cite{oeis}.
\end{con}

As observed in Remark~6.5 of~\cite{PK20}, Conjecture~\ref{cofin1}
can equivalently be formulated for metric spaces. The following
proposition makes explicit why the triangle inequality does not
affect the maximisation problem, see also Proposition~1.5
in~\cite{PK20}.

\begin{prop}\label{ex1}
Let $(X,d)$ be a finite semimetric space. Define $\rho$  as follows:
\begin{equation}\label{e0}
\rho(x,y)=
\begin{cases}
M+d(x,y), &\text{if} \ \;  x\neq y;\\
0, &\text{if} \ \, x=y,
\end{cases}
\end{equation}
where $M=\max\limits_{x,y\in X}d(x,y)$. Then $(X,\rho)$ is a metric space. Moreover the sets of balls in $(X,d)$ and $(X,\rho)$ coincide.
\end{prop}
\begin{proof}
For pairwise distinct $x,y,z\in X$,
\[
\rho(x,y)\leqslant 2M
\leqslant\rho(x,z)+\rho(z,y).
\]
When two of the points coincide, the triangle inequality is
immediate. The other metric axioms follow from those of $d$.

The transformation in~\eqref{e0} preserves the order of all
distances, including zero. Hence $(X,d)$ and $(X,\rho)$ have the
same comparisons of distances (the same ordinal type). For each
centre, the initial segments of its distance spectrum therefore
determine precisely the same balls.
\end{proof}

Conversely, let $(X,L,\delta)$ be a finite ordinal space. By
surjectivity, $L$ is finite, say
$0=\ell_0<\ell_1<\cdots<\ell_t$. Setting $d(x,y)=i$ whenever
$\delta(x,y)=\ell_i$ gives a semimetric on $X$ with the same balls.
Proposition~\ref{ex1} now shows that the three classes of finite
spaces have the same extremal values.

\section{Maximum number of balls in metric spaces of even cardinality}

\begin{thm}\label{t1}
Let $n\geqslant4$ be even. The maximum number of distinct balls
in an $n$-point metric space is $n^2-n$.
\end{thm}
\begin{proof}
Let $a_k$ be the number of distinct balls of cardinality $k$ in
an $n$-point semimetric space. Since the balls with a fixed centre
form a chain under inclusion, $a_k\leqslant n$. Also $a_1=n$ and
$a_n=1$. To see that $a_2\leqslant n-1$, observe that if some
point is not the centre of a two-point ball, the bound is
immediate. Otherwise, every point has a unique nearest neighbour.
Choose a pair of points at minimum positive distance. They are
each other's unique nearest neighbours, so their two-point balls
coincide. Thus
\[
\sum_{k=1}^{n}a_k
\leqslant n+(n-1)+n(n-3)+1=n^2-n.
\]

We now construct a semimetric space attaining this bound.
Let $X=\{x_1,\ldots,x_n\}$, $n=2m$, and $N=\binom n2$.
Assign the distances $1,\ldots,N$ bijectively to the unordered
pairs of distinct points, in three steps.
Set $d(x_i,x_i)=0$ for $1\leqslant i\leqslant n$ and
perform all distance assignments symmetrically.

\textbf{Step 1.} Set $d(x_i,x_{i+1})=i$ for $i=1,\ldots,n-1$.

\textbf{Step 2.} Set $d(x_i,x_{i+m})=N-m+i$ for $i=1,\ldots,m$.
These pairs are disjoint from those in Step~1 since $m\geqslant2$.

\textbf{Step 3.} For each remaining pair $\{x_i,x_j\}$ with $i<j$,
define the key
\[
K(i,j)=\bigl(i,\;2(j-i)\pmod n,\;j-i\bigr),
\]
where the residue is taken in $\{0,\ldots,n-1\}$. Order the remaining
pairs lexicographically by $K(i,j)$ and assign the distances
$n,n+1,\ldots,N-m$ in that order. Example~\ref{ex23} illustrates
the construction for $n=16$.

Define
\[
\bar i=
\begin{cases}
i+m, & 1\leqslant i\leqslant m,\\
i-m, & m<i\leqslant n.
\end{cases}
\]
By Step~2, $x_{\bar i}$ is the unique farthest point from $x_i$.
We call it the antipode of $x_i$. In particular, every proper
ball centred at $x_i$ omits $x_{\bar i}$.

We first describe the order of the points of $X\setminus\{x_r\}$
by increasing distance from $x_r$.

\textbf{Case 1: $1<r<n$.}
The first two points are $x_{r-1}$ and $x_{r+1}$, in this order,
by Step~1. Among the points corresponding to Step~3, those with
index less than $r$ precede those with index greater than $r$,
since the first coordinate of the key is the smaller of the
two indices. The former occur in the order $x_1,\ldots,x_{r-2}$,
with $x_{\bar r}$ omitted if $\bar r<r$. The point $x_{\bar r}$
comes last. Thus the order is
\[
x_{r-1},\ x_{r+1},\quad
\text{left middle points},\quad
\text{right middle points},\quad x_{\bar r}.
\qquad\text{(1)}
\]
The right middle points are ordered by the second and third
coordinates of $K(r,j)$.

\textbf{Subcase $r<m$.} The right middle points occur in the order
\[
x_{r+m+1},\quad
x_{r+q},\ x_{r+m+q}\quad(q=2,\ldots,m-r),\quad
x_{m+1},\ldots,x_{m+r-1}.
\qquad\text{(2)}
\]
Indeed, $2q\equiv2(m+q)\pmod n$ for $1\leqslant q\leqslant m-1$,
and the third coordinate of the key puts $q$ before $m+q$.
The residues $2q$ increase with $q$.
The difference $1$ was used in Step~1 and the difference $m$
in Step~2. For $q>m-r$, only $x_{r+q}$ occurs, because
$r+m+q>n$. Here and below, blocks with empty index ranges
are omitted.

\textbf{Subcases $r=m$ and $r>m$.}
For $r\geqslant m$, every right middle point has $j-r<m$,
so their indices occur in increasing order. For $r=m$ the
list is $x_{m+2},\ldots,x_{n-1}$, since $x_n$ is the
antipode. For $r>m$ it is $x_{r+2},\ldots,x_n$.

\textbf{Case 2: $r=1$.} By Steps~1--3 the order is
\[
x_2,\quad x_{m+2},\quad
x_{q+1},\ x_{m+q+1}\quad(q=2,\ldots,m-1),\quad
x_{m+1}.
\qquad\text{(3)}
\]

\textbf{Case 3: $r=n$.} By Steps~1--3 the order is
\[
x_{n-1},\ x_1,\ldots,x_{m-1},\
x_{m+1},\ldots,x_{n-2},\ x_m.
\qquad\text{(4)}
\]

Since the positive distances assigned to the unordered pairs
are distinct, for each $k=1,\ldots,n$ there is a unique
$k$-point ball centred at $x_r$. Denote it by $S_k(r)$.
We have $S_1(r)=\{x_r\}$ and $S_n(r)=X$. We show that the
only coincidence between proper balls with different centres
is $S_2(1)=S_2(2)=\{x_1,x_2\}$.

\textbf{Type A: two-point balls.}
By Step~1, $S_2(1)=\{x_1,x_2\}$ and
$S_2(r)=\{x_{r-1},x_r\}$ for $r=2,\ldots,n$.
Hence there are $n-1$ distinct two-point balls.

In Types B--E we consider balls of a fixed cardinality
$k$, where $3\leqslant k\leqslant n-1$.

\textbf{Type B: left-stage balls.}
For $1<r<n$, such a ball consists of $x_r$, $x_{r-1}$,
$x_{r+1}$ and an initial segment (possibly empty) of the left
middle points in (1). All $S_k(n)$ also belong to this type.

For $1<r<n$, the largest index of a point in a Type B ball
$S_k(r)$ is $r+1$. For $S_k(n)$ it is $n$. Thus only
the pair $S_k(n-1)$ and $S_k(n)$ requires further comparison
among Type B balls. If $k\leqslant n-2$, then
$x_{n-2}\in S_k(n-1)$ but $x_{n-2}\notin S_k(n)$ by (4).
For $k=n-1$, the two balls omit $x_{m-1}$ and $x_m$,
respectively.

\textbf{Type C: right-stage balls for $1\leqslant r<m$.}
Such a ball $S_k(r)$ consists of $\{x_1,\ldots,x_{r+1}\}$
and a nonempty initial segment of the right middle points
in (2) (or (3) for $r=1$).

Let $S_k(r)$ and $S_k(s)$ be of Type C, with $r<s<m$.
We have $x_{s+1}\in S_k(s)$. Suppose that $x_{s+1}\in S_k(r)$,
since otherwise this point distinguishes the balls.
The point $x_{s+m}$ precedes $x_{s+1}$ in the distance
order at $x_r$, because
\[
2(s+m-r)\pmod n=2(s-r)
<2(s+1-r)=2(s+1-r)\pmod n.
\]
Here $1\leqslant s-r\leqslant m-2$. Therefore
$x_{s+m}\in S_k(r)$, whereas $x_{s+m}\notin S_k(s)$.

Each Type C ball contains $x_{r+m+1}$, whose index is at least
$m+2$. A Type B ball centred at $x_s$ with $s<m$ contains
only points of index at most $s+1\leqslant m$.

Next let $s>m$ and suppose that $x_s\in S_k(r)$ for a
Type C ball $S_k(r)$. We show that $x_{s-m}\in S_k(r)$.
If $s<r+m$, then $s-m\leqslant r-1$; if $s=r+m+1$,
then $x_{s-m}=x_{r+1}$. In both cases $x_{s-m}$ belongs
to $\{x_1,\ldots,x_{r+1}\}$. The case $s=r+m$ is excluded
because $x_s$ would be the antipode of $x_r$. If
$s>r+m+1$, the pairs $\{x_r,x_{s-m}\}$ and $\{x_r,x_s\}$
have identical second key coordinates and
$(s-m)-r<s-r$. Hence $x_{s-m}$ precedes $x_s$ in the
distance order at $x_r$. Since $S_k(s)$ contains $x_s$
but omits its antipode $x_{s-m}$, the two balls are
distinct, whether or not $x_s\in S_k(r)$.

For the centre $x_m$, the largest index in $S_k(m)$ is
at most $m+1$ when $k\leqslant m+1$. If $k\geqslant m+2$,
then $S_k(m)=\{x_1,\ldots,x_k\}$. In the first case,
$x_{r+m+1}$ distinguishes the Type C ball from $S_k(m)$.
In the second case, either $r+m+1>k$ and the same point
distinguishes the balls, or $r+m+1\leqslant k$ and the
point $x_{r+m}$ belongs to $S_k(m)$ but not to $S_k(r)$.

\textbf{Type D: right-stage balls for $m<r<n$.}
The completed left-stage ball is
$\{x_1,\ldots,x_{r+1}\}\setminus\{x_{r-m}\}$ and has
cardinality $r$. The right middle points are then added
in increasing order of their indices. Consequently,
\[
S_k(r)=\{x_1,\ldots,x_{k+1}\}\setminus\{x_{r-m}\},
\qquad m+2\leqslant k,\quad r\leqslant k-1.
\]
Different centres give different omitted points. The
comparison with Type C balls was made above. Also
$S_k(m)=\{x_1,\ldots,x_k\}$ does not contain $x_{k+1}$.

A Type B ball $S_k(s)$ with $s<n$ and the same cardinality
must have $s>m$, since $k\geqslant m+2$, and $k\leqslant s$,
by the cardinality of the completed left-stage ball.
If $s>k$, its largest index $s+1$ exceeds $k+1$.
If $s=k$, it equals
\[
\{x_1,\ldots,x_{k+1}\}\setminus\{x_{k-m}\},
\]
which omits a point different from $x_{r-m}$ since $r<k$.
For the remaining centre $x_n$, the largest index
distinguishes the balls if $k\leqslant n-2$. If $k=n-1$,
then $S_k(n)=X\setminus\{x_m\}$, whereas a Type D ball
omits $x_{r-m}\neq x_m$.

\textbf{Type E: right-stage balls for $r=m$.}
These are
\[
S_k(m)=\{x_1,\ldots,x_k\},
\qquad m+2\leqslant k\leqslant n-1.
\]
The comparisons with Types C and D have already been made.
A Type B ball of this cardinality has centre $x_s$ with
$s>m$ and largest index at least $k+1$, so it cannot
coincide with $S_k(m)$.

By the orders (1)--(4), every ball $S_k(r)$ with
$3\leqslant k\leqslant n-1$ belongs to exactly
one of Types B--E.
We conclude that $S_k(1),\ldots,S_k(n)$ are pairwise
distinct for $3\leqslant k\leqslant n-1$. The total number
of distinct balls is therefore
\[
n+(n-1)+n(n-3)+1=n^2-n.
\]
By Proposition~\ref{ex1}, the constructed semimetric can be
replaced by a metric without changing its balls.
\end{proof}

We state the construction in algorithmic form and then estimate
its computational complexity.

\begin{alg}[Construction of an extremal metric space]
\label{alg:extremal-even}
\leavevmode

\noindent
\textbf{Input:} An even integer $n\geqslant4$ corresponding to the number of points in a metric space.

\noindent
\textbf{Output:} A distance matrix of a metric space on
$X=\{x_1,\ldots,x_n\}$ having exactly $n^2-n$ distinct balls.

Let us define $m=n/2$ and $N=\binom n2$. First construct a semimetric
$d$ on $X$. Set $d(x_i,x_i)=0$ for $1\leqslant i\leqslant n$,
and perform every subsequent assignment symmetrically.

\noindent
\begin{boxedminipage}{\textwidth}
%\begin{description}[leftmargin=*, labelsep=0.5em]
\begin{description}[style=multiline,
    leftmargin=5em,
    labelwidth=4.5em,
    labelsep=0.5em]
\item[STEP 1]
For $i=1,\ldots,n-1$, set
$$
d(x_i,x_{i+1})=d(x_{i+1},x_i)=i.
$$

\item[STEP 2]
For $i=1,\ldots,m$, set
$$
d(x_i,x_{i+m})=d(x_{i+m},x_i)=N-m+i.
$$

\item[STEP 3]
Form the set of remaining index pairs
$$
\mathcal P=
\{(i,j):1\leqslant i<j\leqslant n,\ j-i\notin\{1,m\}\}.
$$
Order these pairs increasingly by the lexicographic order of
$$
K(i,j)=
\bigl(i,\;2(j-i)\bmod n,\;j-i\bigr),
$$
where the residue belongs to $\{0,1,\ldots,n-1\}$.
Writing the resulting ordered pairs as
$$
(i_1,j_1),\ldots,(i_L,j_L),
\qquad
L=N-(n-1)-m,
$$
set
$$
d(x_{i_t},x_{j_t})=d(x_{j_t},x_{i_t})=n+t-1,
\qquad t=1,\ldots,L.
$$
Thus the remaining distances $n,n+1,\ldots,N-m$ are
assigned consecutively.

\item[STEP 4]
Return the matrix of the metric
$$
\rho(x_i,x_j)=
\begin{cases}
0, & i=j,\\
N+d(x_i,x_j), & i\neq j.
\end{cases}
$$
This conversion may be performed in place.
\end{description}
\end{boxedminipage}
\end{alg}

The first three steps reproduce exactly the semimetric
construction in the proof of Theorem~\ref{t1}. Its nonzero
distances are precisely $1,\ldots,N$, so the last step applies
Proposition~\ref{ex1} with $M=N$. Consequently, the resulting
metric has the same balls as the constructed semimetric and
attains the maximum $n^2-n$.

\begin{prop}\label{prop:construction-complexity}
Algorithm~\ref{alg:extremal-even} admits an implementation
that constructs an extremal metric space in
$\Theta(n^2)$ time and $O(1)$ additional space,
excluding the output distance matrix.
The time and total space bounds are asymptotically optimal.
\end{prop}

\begin{proof}
It suffices to show that the pairs in Step~3 can be generated
directly in the prescribed lexicographic order without
storing or sorting their keys.

Initialize a counter $c=n$ and perform the following
operations:
\begin{enumerate}
\item Process $i=1,\ldots,n-1$ in increasing order.
\item For each fixed $i$, process $q=1,\ldots,m-1$
in increasing order.
\item For each $(i,q)$, consider first $\Delta=q$
and then $\Delta=m+q$. If $\Delta\neq 1$ and
$i+\Delta\leqslant n$, set
\[
d(x_i,x_{i+\Delta})=d(x_{i+\Delta},x_i)=c
\]
and increase $c$ by one.
\end{enumerate}

Every difference
\[
\Delta\in\{2,\ldots,n-1\}\setminus\{m\}
\]
has a unique representation as either $q$ or $m+q$,
where $1\leqslant q\leqslant m-1$. Since $n=2m$, we have
\[
2q\bmod n=2(m+q)\bmod n=2q.
\]
Thus, for a fixed $i$, processing $q$ in increasing order
gives the required ordering with respect to the second
component of the key $K(i,j)$, while considering $q$
before $m+q$ gives the required ordering with respect to
the third component. Processing $i$ in increasing order
ensures the required ordering with respect to the first
component.

The conditions $\Delta\neq 1$ and $i+\Delta\leqslant n$
exclude precisely the chain pairs and the candidates
with indices outside $\{1,\ldots,n\}$.
The difference $\Delta=m$
never occurs. Hence every pair in $\mathcal P$ is
generated exactly once and in the prescribed
lexicographic order.

The traversal performs exactly
\[
2(n-1)(m-1)=(n-1)(n-2)=\Theta(n^2)
\]
candidate checks. Each check takes constant time,
and only a constant number of machine words is required
in addition to the distance matrix. The remaining
steps of the algorithm, including the in-place conversion
of the semimetric into a metric, require $O(n^2)$ time
and $O(1)$ additional words of memory.

An explicitly stored $n\times n$ distance matrix
occupies $\Theta(n^2)$ words, and writing its entries
requires $\Omega(n^2)$ time. Therefore, both the time
and total space bounds are optimal.
\end{proof}

\begin{rem}
An implementation of Step~3 that first stores all pairs
in $\mathcal P$ together with their keys and then sorts
them using mergesort takes $O(n^2\log n)$ time and
uses $\Theta(n^2)$ additional words of memory.
The implementation described in the proof of
Proposition~\ref{prop:construction-complexity}
avoids both sorting and storing the keys.
\end{rem}

\begin{exa}\label{ex23}
For $n=16$ we have $m=8$ and $N=120$. The first two
steps of Algorithm~\ref{alg:extremal-even} give the
distances $d(x_i,x_{i+1})=i$ for $1\leqslant i\leqslant15$
and $d(x_i,x_{i+8})=112+i$ for $1\leqslant i\leqslant8$.
Step~3 assigns the remaining distances $16,\ldots,112$;
the corresponding keys and assignments are listed in Appendix~1.

%For a fixed $i$, sorting by the second and third components of the key yields the ordered sequence of differences $\Delta = j - i$: $9, 2, 10, 3, 11, 4, 12, 5, 13, 6, 14, 7, 15$.

Table~\ref{tab1} in Appendix~1 gives the semimetric distance matrix. In
Table~\ref{tab2}, the row labelled $i$ lists the indices of
the points of $X\setminus\{x_i\}$ in increasing order of
their distances from $x_i$.
\end{exa}

\section{Maximum number of balls in metric spaces of odd cardinality}

The following lemma accounts for the difference between the even and odd cases.

\begin{lem}\label{lem1}
Let $(X,d)$ be a finite semimetric space with $|X|=n\geqslant 3$, where $n$ is odd.  Then the number of distinct balls that contain exactly
\(n-1\) points is at most \(n-1\), and this bound is sharp.
\end{lem}

\begin{proof}
An $(n-1)$-point ball centred at $x$ exists precisely when
$x$ has a unique farthest point $y$, and then this ball is
$X\setminus\{y\}$. Suppose there are $n$ distinct
$(n-1)$-point balls. Since each point is the centre of at
most one $(n-1)$-point ball, every point must be the centre
of such a ball. The distinctness of these balls implies that
their omitted points are distinct. Thus each $x\in X$ has
a unique farthest point $f(x)$, and the map $f\colon X\to X$
is a permutation without fixed points.

If $f$ has a cycle $x_1\mapsto x_2\mapsto\cdots\mapsto
x_k\mapsto x_1$ of length $k\geqslant3$, the uniqueness of
the farthest point gives
\[
d(x_{i-1},x_i)<d(x_i,x_{i+1})
\]
for every $i$, with indices taken modulo $k$. Consequently,
\[
d(x_1,x_2)<d(x_2,x_3)<\cdots<d(x_k,x_1)<d(x_1,x_2),
\]
a contradiction. Thus $f$ is a fixed-point-free involution,
which contradicts the odd cardinality of $X$.

For sharpness, let $n=2m+1$ and
$X=\{a_1,b_1,\ldots,a_m,b_m,c\}$. Define a semimetric
$d$ by setting $d(a_i,b_i)=2$ for $i=1,\ldots,m$,
$d(c,a_1)=3/2$, and assigning the distance $1$ to all
other unordered pairs of distinct points, with $d(x,x)=0$.
The $2m=n-1$ balls
\[
B_{3/2}[a_i]=X\setminus\{b_i\},\qquad
B_{3/2}[b_i]=X\setminus\{a_i\},
\quad i=1,\ldots,m,
\]
are distinct. Note that $B_1[c]=B_1[b_1]$.
\end{proof}

\begin{thm}\label{t2}
Let $n\geqslant5$ be odd. The maximum number of distinct balls
in an $n$-point metric space is $n^2-n-1$.
\end{thm}

\begin{proof}
As in the proof of Theorem~\ref{t1}, let $a_k$ denote the
number of distinct balls of cardinality $k$. We have
$a_1=n$, $a_2\leqslant n-1$, $a_n=1$ and $a_k\leqslant n$
for $3\leqslant k\leqslant n-2$. By Lemma~\ref{lem1},
$a_{n-1}\leqslant n-1$. Hence
\[
\sum_{k=1}^{n}a_k
\leqslant n+(n-1)+n(n-4)+(n-1)+1=n^2-n-1.
\]

Put $q=n-1=2m$. Let $(Y,d_0)$, where
$Y=\{x_1,\ldots,x_q\}$, be the extremal semimetric space
constructed in the proof of Theorem~\ref{t1}. It has
$q^2-q$ distinct balls, and for each $i$, the unique
farthest point from $x_i$ is $x_{\bar i}$, where
\[
\bar i=
\begin{cases}
i+m, & 1\leqslant i\leqslant m,\\
i-m, & m<i\leqslant q.
\end{cases}
\]
Set
\[
F_i=d_0(x_i,x_{\bar i}),\qquad
A_i=\max\{d_0(x_i,x_j):j\neq i,\ j\neq\bar i\}.
\]
Since $A_i<F_i$, we can choose pairwise distinct numbers
$c_1,\ldots,c_q$ such that $A_i<c_i<F_i$ for all $i$,
also avoiding the finitely many distances of $(Y,d_0)$.

Adjoin a point $z$ to $Y$ and extend $d_0$ to a semimetric
$d$ on $X=Y\cup\{z\}$ by setting
\[
d(x_i,z)=d(z,x_i)=c_i,\qquad d(z,z)=0.
\]
At each old centre $x_i$, the point $z$ appears immediately
before $x_{\bar i}$ in order of increasing distance.
Consequently, all proper balls of $(Y,d_0)$ remain balls
of $(X,d)$. The set $Y$ itself is no longer a ball: at
every old centre, $z$ is closer than the antipode, and a
ball centred at $z$ contains $z$. This gives $q^2-q-1$
distinct balls not containing $z$.

Each old centre gives one further proper ball, namely
$X\setminus\{x_{\bar i}\}$. There are $q$ such balls, all
of cardinality $q$ and distinct by bijectivity of the
antipodal map. At $z$, there is one ball of each cardinality
$1,\ldots,q+1$. The balls of cardinalities $1,\ldots,q-1$
are new, since they contain $z$ and all previously counted
balls containing $z$ have cardinality $q$. If $x_j$ is
the farthest point from $z$, the $q$-point ball centred at $z$ is
$X\setminus\{x_j\}$, which has already been counted.
Including $X$, we obtain
\[
(q^2-q-1)+q+(q-1)+1=q^2+q-1=n^2-n-1
\]
distinct balls. Proposition~\ref{ex1} completes the passage
from the semimetric to a metric.
\end{proof}

\section{Conclusion}

Theorems~\ref{t1} and~\ref{t2} determine the maximum
number of distinct balls in finite metric spaces of
cardinality at least four. For completeness, we consider
the cases $n=1,2,3$.

If $n=1$, then the whole space is its only ball, so
$b_1=1$. If $n=2$, then both singletons and the whole
space are balls. Hence $b_2=3$.

Let now $X=\{x_1,x_2,x_3\}$. After a suitable relabelling
of the points, we may assume that
\[
d(x_1,x_2)\leqslant d(x_1,x_3)
\leqslant d(x_2,x_3).
\]
The set $\{x_2,x_3\}$ cannot be a ball. Indeed, any
ball centred at either $x_2$ or $x_3$ and containing
both these points also contains $x_1$. Thus at most
two two-point subsets of $X$ can be balls, and
\[
b_3\leqslant 3+2+1=6.
\]

Moreover, if $d(x_1,x_3)<d(x_2,x_3)$, then both
$\{x_1,x_2\}$ and $\{x_1,x_3\}$ are balls. If
$d(x_1,x_3)=d(x_2,x_3)$, then $\{x_1,x_3\}$ cannot
be a ball either. Consequently, a three-point metric
space has exactly six distinct balls if and only if
its diameter is attained at exactly one unordered pair
of points. The bound is attained, for example, by the metric
space $\{0,1,3\}\subset\mathbb{R}$ equipped with the usual
distance. Hence $b_3=6$.

Combining these observations with Theorems~\ref{t1}
and~\ref{t2}, we obtain
\[
b_n=
\begin{cases}
1, & n=1,\\
3, & n=2,\\
6, & n=3,\\
n^2-n, & n\geqslant4 \text{ is even},\\
n^2-n-1, & n\geqslant5 \text{ is odd}.
\end{cases}
\]

Note that the distinction between balls of cardinalities
$2$ and $n-1$, essential in the proof of
Theorem~\ref{t2}, disappears when $n=3$.

The sequence $(b_n)$ begins with
\[
1,\ 3,\ 6,\ 12,\ 19,\ 30,\ 41,\ 56,\ 71,\ 90,\ 109,\
132,\ 155,\ 182,\ 209,\ 240,\ldots.
\]
Its first five terms coincide with those of the
sequence A263511 in Conjecture~\ref{cofin1}.
The first discrepancy occurs at $n=6$, where $b_6=30$
rather than $29$. This disproves Conjecture~6.1
of~\cite{PK20}.

As of December 2026, the sequence $(b_n)_{n\geqslant1}$
was not listed in the On-Line Encyclopedia of Integer
Sequences~\cite{oeis}.

\textbf{Acknowledgements.} This paper was written with the support of the INI-LMS Rebuild Ukraine scheme at the University of Liverpool.

\textbf{Declaration of AI use.} The initial ideas and preliminary analysis of the problem were developed by the authors prior to the use of AI. The conjecture concerning the exact extremal values was subsequently formulated through discussions with ChatGPT (OpenAI, GPT-5.5) in June 2026. During these discussions, ChatGPT proposed Algorithm 2.2, which was subsequently finalised by the authors. The authors take full responsibility for the mathematical results, their proofs, and the contents of the paper.

\newpage
\appendix
\section{Matrices, Sorted Keys and Distance Assignments}
\label{app:matrices}

\begin{center}
\small % Уменьшаем размер шрифта для матрицы, чтобы она поместилась на странице
\begingroup
\setlength{\arraycolsep}{4pt} % Настройка отступов между столбцами под уменьшенный шрифт
\[
\begin{array}{c|*{16}{c}}
 & x_{1} & x_{2} & x_{3} & x_{4} & x_{5} & x_{6} & x_{7} & x_{8} & x_{9} & x_{10} & x_{11} & x_{12} & x_{13} & x_{14} & x_{15} & x_{16} \\\hline
x_{1} & 0 & 1 & 17 & 19 & 21 & 23 & 25 & 27 & 113 & 16 & 18 & 20 & 22 & 24 & 26 & 28 \\
x_{2} & 1 & 0 & 2 & 30 & 32 & 34 & 36 & 38 & 40 & 114 & 29 & 31 & 33 & 35 & 37 & 39 \\
x_{3} & 17 & 2 & 0 & 3 & 42 & 44 & 46 & 48 & 50 & 51 & 115 & 41 & 43 & 45 & 47 & 49 \\
x_{4} & 19 & 30 & 3 & 0 & 4 & 53 & 55 & 57 & 59 & 60 & 61 & 116 & 52 & 54 & 56 & 58 \\
x_{5} & 21 & 32 & 42 & 4 & 0 & 5 & 63 & 65 & 67 & 68 & 69 & 70 & 117 & 62 & 64 & 66 \\
x_{6} & 23 & 34 & 44 & 53 & 5 & 0 & 6 & 72 & 74 & 75 & 76 & 77 & 78 & 118 & 71 & 73 \\
x_{7} & 25 & 36 & 46 & 55 & 63 & 6 & 0 & 7 & 80 & 81 & 82 & 83 & 84 & 85 & 119 & 79 \\
x_{8} & 27 & 38 & 48 & 57 & 65 & 72 & 7 & 0 & 8 & 86 & 87 & 88 & 89 & 90 & 91 & 120 \\
x_{9} & 113 & 40 & 50 & 59 & 67 & 74 & 80 & 8 & 0 & 9 & 92 & 93 & 94 & 95 & 96 & 97 \\
x_{10} & 16 & 114 & 51 & 60 & 68 & 75 & 81 & 86 & 9 & 0 & 10 & 98 & 99 & 100 & 101 & 102 \\
x_{11} & 18 & 29 & 115 & 61 & 69 & 76 & 82 & 87 & 92 & 10 & 0 & 11 & 103 & 104 & 105 & 106 \\
x_{12} & 20 & 31 & 41 & 116 & 70 & 77 & 83 & 88 & 93 & 98 & 11 & 0 & 12 & 107 & 108 & 109 \\
x_{13} & 22 & 33 & 43 & 52 & 117 & 78 & 84 & 89 & 94 & 99 & 103 & 12 & 0 & 13 & 110 & 111 \\
x_{14} & 24 & 35 & 45 & 54 & 62 & 118 & 85 & 90 & 95 & 100 & 104 & 107 & 13 & 0 & 14 & 112 \\
x_{15} & 26 & 37 & 47 & 56 & 64 & 71 & 119 & 91 & 96 & 101 & 105 & 108 & 110 & 14 & 0 & 15 \\
x_{16} & 28 & 39 & 49 & 58 & 66 & 73 & 79 & 120 & 97 & 102 & 106 & 109 & 111 & 112 & 15 & 0 \\
\end{array}
\]
\endgroup
\captionof{table}{The distance matrix of the space $(X,d)$.}
\label{tab1}
\end{center}

\begin{center}
\[
\begin{array}{c*{15}{l}}
 %x_i \text{ \textbackslash \ Порядок} & 1 & 2 & 3 & 4 & 5 & 6 & 7 & 8 & 9 & 10 & 11 & 12 & 13 & 14 & 15 \\\hline
1 & 2 & 10 & 3 & 11 & 4 & 12 & 5 & 13 & 6 & 14 & 7 & 15 & 8 & 16 & 9 \\
2 & 1 & 3 & 11 & 4 & 12 & 5 & 13 & 6 & 14 & 7 & 15 & 8 & 16 & 9 & 10 \\
3 & 2 & 4 & 1 & 12 & 5 & 13 & 6 & 14 & 7 & 15 & 8 & 16 & 9 & 10 & 11 \\
4 & 3 & 5 & 1 & 2 & 13 & 6 & 14 & 7 & 15 & 8 & 16 & 9 & 10 & 11 & 12 \\
5 & 4 & 6 & 1 & 2 & 3 & 14 & 7 & 15 & 8 & 16 & 9 & 10 & 11 & 12 & 13 \\
6 & 5 & 7 & 1 & 2 & 3 & 4 & 15 & 8 & 16 & 9 & 10 & 11 & 12 & 13 & 14 \\
7 & 6 & 8 & 1 & 2 & 3 & 4 & 5 & 16 & 9 & 10 & 11 & 12 & 13 & 14 & 15 \\
8 & 7 & 9 & 1 & 2 & 3 & 4 & 5 & 6 & 10 & 11 & 12 & 13 & 14 & 15 & 16 \\
9 & 8 & 10 & 2 & 3 & 4 & 5 & 6 & 7 & 11 & 12 & 13 & 14 & 15 & 16 & 1 \\
10 & 9 & 11 & 1 & 3 & 4 & 5 & 6 & 7 & 8 & 12 & 13 & 14 & 15 & 16 & 2 \\
11 & 10 & 12 & 1 & 2 & 4 & 5 & 6 & 7 & 8 & 9 & 13 & 14 & 15 & 16 & 3 \\
12 & 11 & 13 & 1 & 2 & 3 & 5 & 6 & 7 & 8 & 9 & 10 & 14 & 15 & 16 & 4 \\
13 & 12 & 14 & 1 & 2 & 3 & 4 & 6 & 7 & 8 & 9 & 10 & 11 & 15 & 16 & 5 \\
14 & 13 & 15 & 1 & 2 & 3 & 4 & 5 & 7 & 8 & 9 & 10 & 11 & 12 & 16 & 6 \\
15 & 14 & 16 & 1 & 2 & 3 & 4 & 5 & 6 & 8 & 9 & 10 & 11 & 12 & 13 & 7 \\
16 & 15 & 1 & 2 & 3 & 4 & 5 & 6 & 7 & 9 & 10 & 11 & 12 & 13 & 14 & 8 \\
\end{array}
\]
\captionof{table}{Matrix of point distance orders for a space $(X,d)$ with $n = 16$.}
\label{tab2}
\end{center}

\newpage

The lexicographic ordering keys $K(i, j) = (i, 2(j - i) \pmod{16}, j - i)$ and their corresponding distance assignments for Step 3 (with $n = 16$) are structured as follows:

\begin{itemize}
    \item[] \textbf{For $i = 1$:}
    \begin{itemize}
        \item[] $K(1, 10) = (1, 2, 9) \implies d(x_1, x_{10}) = 16$,
        \item[] $K(1, 3) = (1, 4, 2) \implies d(x_1, x_3) = 17$,
        \item[] $K(1, 11) = (1, 4, 10) \implies d(x_1, x_{11}) = 18$,
        \item[] $K(1, 4) = (1, 6, 3) \implies d(x_1, x_4) = 19$,
        \item[] $K(1, 12) = (1, 6, 11) \implies d(x_1, x_{12}) = 20$,
        \item[] $K(1, 5) = (1, 8, 4) \implies d(x_1, x_5) = 21$,
        \item[] $K(1, 13) = (1, 8, 12) \implies d(x_1, x_{13}) = 22$,
        \item[] $K(1, 6) = (1, 10, 5) \implies d(x_1, x_6) = 23$,
        \item[] $K(1, 14) = (1, 10, 13) \implies d(x_1, x_{14}) = 24$,
        \item[] $K(1, 7) = (1, 12, 6) \implies d(x_1, x_7) = 25$,
        \item[] $K(1, 15) = (1, 12, 14) \implies d(x_1, x_{15}) = 26$,
        \item[] $K(1, 8) = (1, 14, 7) \implies d(x_1, x_8) = 27$,
        \item[] $K(1, 16) = (1, 14, 15) \implies d(x_1, x_{16}) = 28$.
    \end{itemize}

    \item[] \textbf{For $i = 2$:}
    \begin{itemize}
        \item[] $K(2, 11) = (2, 2, 9) \implies d(x_2, x_{11}) = 29$,
        \item[] $K(2, 4) = (2, 4, 2) \implies d(x_2, x_4) = 30$,
        \item[] $K(2, 12) = (2, 4, 10) \implies d(x_2, x_{12}) = 31$,
        \item[] $K(2, 5) = (2, 6, 3) \implies d(x_2, x_5) = 32$,
        \item[] $K(2, 13) = (2, 6, 11) \implies d(x_2, x_{13}) = 33$,
        \item[] $K(2, 6) = (2, 8, 4) \implies d(x_2, x_6) = 34$,
        \item[] $K(2, 14) = (2, 8, 12) \implies d(x_2, x_{14}) = 35$,
        \item[] $K(2, 7) = (2, 10, 5) \implies d(x_2, x_7) = 36$,
        \item[] $K(2, 15) = (2, 10, 13) \implies d(x_2, x_{15}) = 37$,
        \item[] $K(2, 8) = (2, 12, 6) \implies d(x_2, x_8) = 38$,
        \item[] $K(2, 16) = (2, 12, 14) \implies d(x_2, x_{16}) = 39$,
        \item[] $K(2, 9) = (2, 14, 7) \implies d(x_2, x_9) = 40$.
    \end{itemize}

    \item[] \textbf{For $i = 3$:}
    \begin{itemize}
        \item[] $K(3, 12) = (3, 2, 9) \implies d(x_3, x_{12}) = 41$,
        \item[] $K(3, 5) = (3, 4, 2) \implies d(x_3, x_5) = 42$,
        \item[] $K(3, 13) = (3, 4, 10) \implies d(x_3, x_{13}) = 43$,
        \item[] $K(3, 6) = (3, 6, 3) \implies d(x_3, x_6) = 44$,
        \item[] $K(3, 14) = (3, 6, 11) \implies d(x_3, x_{14}) = 45$,
        \item[] $K(3, 7) = (3, 8, 4) \implies d(x_3, x_7) = 46$,
        \item[] $K(3, 15) = (3, 8, 12) \implies d(x_3, x_{15}) = 47$,
        \item[] $K(3, 8) = (3, 10, 5) \implies d(x_3, x_8) = 48$,
        \item[] $K(3, 16) = (3, 10, 13) \implies d(x_3, x_{16}) = 49$,
        \item[] $K(3, 9) = (3, 12, 6) \implies d(x_3, x_9) = 50$,
        \item[] $K(3, 10) = (3, 14, 7) \implies d(x_3, x_{10}) = 51$.
    \end{itemize}

    \item[] \textbf{For $i = 4$:}
    \begin{itemize}
        \item[] $K(4, 13) = (4, 2, 9) \implies d(x_4, x_{13}) = 52$,
        \item[] $K(4, 6) = (4, 4, 2) \implies d(x_4, x_6) = 53$,
        \item[] $K(4, 14) = (4, 4, 10) \implies d(x_4, x_{14}) = 54$,
        \item[] $K(4, 7) = (4, 6, 3) \implies d(x_4, x_7) = 55$,
        \item[] $K(4, 15) = (4, 6, 11) \implies d(x_4, x_{15}) = 56$,
        \item[] $K(4, 8) = (4, 8, 4) \implies d(x_4, x_8) = 57$,
        \item[] $K(4, 16) = (4, 8, 12) \implies d(x_4, x_{16}) = 58$,
        \item[] $K(4, 9) = (4, 10, 5) \implies d(x_4, x_9) = 59$,
        \item[] $K(4, 10) = (4, 12, 6) \implies d(x_4, x_{10}) = 60$,
        \item[] $K(4, 11) = (4, 14, 7) \implies d(x_4, x_{11}) = 61$.
    \end{itemize}

    \item[] \textbf{For $i = 5$:}
    \begin{itemize}
        \item[] $K(5, 14) = (5, 2, 9) \implies d(x_5, x_{14}) = 62$,
        \item[] $K(5, 7) = (5, 4, 2) \implies d(x_5, x_7) = 63$,
        \item[] $K(5, 15) = (5, 4, 10) \implies d(x_5, x_{15}) = 64$,
        \item[] $K(5, 8) = (5, 6, 3) \implies d(x_5, x_8) = 65$,
        \item[] $K(5, 16) = (5, 6, 11) \implies d(x_5, x_{16}) = 66$,
        \item[] $K(5, 9) = (5, 8, 4) \implies d(x_5, x_9) = 67$,
        \item[] $K(5, 10) = (5, 10, 5) \implies d(x_5, x_{10}) = 68$,
        \item[] $K(5, 11) = (5, 12, 6) \implies d(x_5, x_{11}) = 69$,
        \item[] $K(5, 12) = (5, 14, 7) \implies d(x_5, x_{12}) = 70$.
    \end{itemize}

    \item[] \textbf{For $i = 6$:}
    \begin{itemize}
        \item[] $K(6, 15) = (6, 2, 9) \implies d(x_6, x_{15}) = 71$,
        \item[] $K(6, 8) = (6, 4, 2) \implies d(x_6, x_8) = 72$,
        \item[] $K(6, 16) = (6, 4, 10) \implies d(x_6, x_{16}) = 73$,
        \item[] $K(6, 9) = (6, 6, 3) \implies d(x_6, x_9) = 74$,
        \item[] $K(6, 10) = (6, 8, 4) \implies d(x_6, x_{10}) = 75$,
        \item[] $K(6, 11) = (6, 10, 5) \implies d(x_6, x_{11}) = 76$,
        \item[] $K(6, 12) = (6, 12, 6) \implies d(x_6, x_{12}) = 77$,
        \item[] $K(6, 13) = (6, 14, 7) \implies d(x_6, x_{13}) = 78$.
    \end{itemize}

    \item[] \textbf{For $i = 7$:}
    \begin{itemize}
        \item[] $K(7, 16) = (7, 2, 9) \implies d(x_7, x_{16}) = 79$,
        \item[] $K(7, 9) = (7, 4, 2) \implies d(x_7, x_9) = 80$,
        \item[] $K(7, 10) = (7, 6, 3) \implies d(x_7, x_{10}) = 81$,
        \item[] $K(7, 11) = (7, 8, 4) \implies d(x_7, x_{11}) = 82$,
        \item[] $K(7, 12) = (7, 10, 5) \implies d(x_7, x_{12}) = 83$,
        \item[] $K(7, 13) = (7, 12, 6) \implies d(x_7, x_{13}) = 84$,
        \item[] $K(7, 14) = (7, 14, 7) \implies d(x_7, x_{14}) = 85$.
    \end{itemize}

    \item[] \textbf{For $i = 8$:}
    \begin{itemize}
        \item[] $K(8, 10) = (8, 4, 2) \implies d(x_8, x_{10}) = 86$,
        \item[] $K(8, 11) = (8, 6, 3) \implies d(x_8, x_{11}) = 87$,
        \item[] $K(8, 12) = (8, 8, 4) \implies d(x_8, x_{12}) = 88$,
        \item[] $K(8, 13) = (8, 10, 5) \implies d(x_8, x_{13}) = 89$,
        \item[] $K(8, 14) = (8, 12, 6) \implies d(x_8, x_{14}) = 90$,
        \item[] $K(8, 15) = (8, 14, 7) \implies d(x_8, x_{15}) = 91$.
    \end{itemize}

    \item[] \textbf{For $i = 9$:}
    \begin{itemize}
        \item[] $K(9, 11) = (9, 4, 2) \implies d(x_9, x_{11}) = 92$,
        \item[] $K(9, 12) = (9, 6, 3) \implies d(x_9, x_{12}) = 93$,
        \item[] $K(9, 13) = (9, 8, 4) \implies d(x_9, x_{13}) = 94$,
        \item[] $K(9, 14) = (9, 10, 5) \implies d(x_9, x_{14}) = 95$,
        \item[] $K(9, 15) = (9, 12, 6) \implies d(x_9, x_{15}) = 96$,
        \item[] $K(9, 16) = (9, 14, 7) \implies d(x_9, x_{16}) = 97$.
    \end{itemize}

    \item[] \textbf{For $i = 10$:}
    \begin{itemize}
        \item[] $K(10, 12) = (10, 4, 2) \implies d(x_{10}, x_{12}) = 98$,
        \item[] $K(10, 13) = (10, 6, 3) \implies d(x_{10}, x_{13}) = 99$,
        \item[] $K(10, 14) = (10, 8, 4) \implies d(x_{10}, x_{14}) = 100$,
        \item[] $K(10, 15) = (10, 10, 5) \implies d(x_{10}, x_{15}) = 101$,
        \item[] $K(10, 16) = (10, 12, 6) \implies d(x_{10}, x_{16}) = 102$.
    \end{itemize}

    \item[] \textbf{For $i = 11$:}
    \begin{itemize}
        \item[] $K(11, 13) = (11, 4, 2) \implies d(x_{11}, x_{13}) = 103$,
        \item[] $K(11, 14) = (11, 6, 3) \implies d(x_{11}, x_{14}) = 104$,
        \item[] $K(11, 15) = (11, 8, 4) \implies d(x_{11}, x_{15}) = 105$,
        \item[] $K(11, 16) = (11, 10, 5) \implies d(x_{11}, x_{16}) = 106$.
    \end{itemize}

    \item[] \textbf{For $i = 12$:}
    \begin{itemize}
        \item[] $K(12, 14) = (12, 4, 2) \implies d(x_{12}, x_{14}) = 107$,
        \item[] $K(12, 15) = (12, 6, 3) \implies d(x_{12}, x_{15}) = 108$,
        \item[] $K(12, 16) = (12, 8, 4) \implies d(x_{12}, x_{16}) = 109$.
    \end{itemize}

    \item[] \textbf{For $i = 13$:}
    \begin{itemize}
        \item[] $K(13, 15) = (13, 4, 2) \implies d(x_{13}, x_{15}) = 110$,
        \item[] $K(13, 16) = (13, 6, 3) \implies d(x_{13}, x_{16}) = 111$.
    \end{itemize}

    \item[] \textbf{For $i = 14$:}
    \begin{itemize}
        \item[] $K(14, 16) = (14, 4, 2) \implies d(x_{14}, x_{16}) = 112$.
    \end{itemize}
\end{itemize}

\end{document}